\documentclass[11pt, reqno]{amsart}
\usepackage{amssymb}
\usepackage{amsmath}
\usepackage{enumerate}
\usepackage{mathrsfs}
\usepackage{mathtools}
\usepackage{amsfonts}
\usepackage{color}
\usepackage{vmargin}
\usepackage{amsthm}
\usepackage{hyperref}
\usepackage{caption}
\usepackage{csquotes}
\usepackage{graphicx} 
\usepackage{subcaption}
\usepackage{xcolor}
\usepackage{physics}
\usepackage{bbm}
\usepackage{capt-of}
\usepackage[normalem]{ulem}
\usepackage{comment}
\usepackage{isomath}
\usepackage[makeroom]{cancel}
\usepackage[nopar]{lipsum}
\usepackage{esint}
\usepackage{needspace}
\usepackage{enumitem}

\usepackage{tikz}
\usepackage{pgfplots}
\pgfplotsset{compat=1.13}

\def\XXint#1#2#3{{\setbox0=\hbox{$#1{#2#3}{\int}$ }
		\vcenter{\hbox{$#2#3$ }}\kern-.6\wd0}}

\usepackage[utf8]{inputenc}
\usepackage[T1]{fontenc}

\newcommand\restr[2]{{
  \left.\kern-\nulldelimiterspace 
  #1 
  \littletaller 
  \right|_{#2} 
  }}

\newcommand{\littletaller}{\mathchoice{\vphantom{\big|}}{}{}{}}

\long\def\symbolfootnote[#1]#2{\begingroup%
	\def\thefootnote{\fnsymbol{footnote}}\footnote[#1]{#2}\endgroup}

\setmarginsrb{20mm}{20mm}{20mm}{20mm}{10mm}{10mm}{10mm}{10mm}

\newtheoremstyle{definition}
{3ex}
{3ex}
{\upshape}
{}
{\bfseries}
{.}
{.5em}
{\thmname{#1}\thmnumber{ #2}\thmnote{ (#3)}}

\newtheoremstyle{remark}
{}{}{}{}{\bfseries}{.}{.5em}{{\thmname{#1 }}{\thmnumber{#2}}{\thmnote{ (#3)}}}
\theoremstyle{remboldstyle}

\RequirePackage{amsthm}
\newcommand{\brac}[1]{\left({#1}\right)}
\newcommand{\bracl}[1]{\left[#1\right]}

\theoremstyle{definition}
\newtheorem{defi}{Definition}[section]

\newtheorem{tw}[defi]{Theorem}
\newtheorem{lem}[defi]{Lemma}
\newtheorem{cor}[defi]{Corollary}

\newtheorem{prop}[defi]{Proposition}

\newtheorem*{obs*}{Simple well-known facts}

\newtheorem*{tw*}{Theorem}

\newtheorem{twmainA}{Theorem}

\def\={\hspace{-3mm}&=&\hspace{-3mm}}

\begin{document}
	
\date{}

	\title[\bf A topological analogue of the Steinhaus Chessboard Theorem]{\bf A topological analogue of the Steinhaus Chessboard Theorem}
	
	\author{Micha{\l} Dybowski}
	
	\maketitle
	\begin{abstract}
	We establish a dimension-theoretic generalization of an equivalent version of the classical Lebesgue Covering Theorem. Our result answers in the affirmative a question posed in \cite{dybowski2026lebesgue} and yields a~stronger conclusion in a more general setting. It also constitutes a topological analogue of the strong version of the $n$-dimensional Steinhaus Chessboard Theorem, which follows as a corollary. Moreover, the Mazurkiewicz Theorem can be deduced from our main result.
	\end{abstract}
	\bigskip
	
	\medskip
	
	
\section{Introduction}\label{sec:intro}
One of the fundamental results of dimension theory is the Lebesgue Covering Theorem \cite{lebesgue1911non,lebesgue1921correspondances}, \cite[Theorem~1.8.20]{engelkingdimension}, which led to the definition of covering dimension and played a pivotal role in the development of dimension theory. This theorem establishes a remarkable connection between the dimension of a Euclidean space and the combinatorial properties of covers of its subsets and can be stated as follows.

\begin{tw}[Lebesgue Covering Theorem]\label{tw:lebesguecovering}
   Let $n \in \mathbb{N}$. If $\mathcal{F}$ is a finite closed cover of $I^n$ no member of which meets two opposite faces of $I^n$, then at least $n+1$ members of $\mathcal{F}$ have a nonempty intersection.
\end{tw}

In particular, Theorem~\ref{tw:lebesguecovering} implies that whenever the $n$-dimensional unit cube is covered by finitely many closed sets of diameter less than one, then at least $n+1$ of them have a nonempty intersection. It is worth noting that the Lebesgue Covering Theorem is equivalent to the Brouwer Fixed Point Theorem \cite[Problem 1.8.B (a)]{engelkingdimension}.

A closely related result is the Knaster--Kuratowski--Mazurkiewicz (KKM) Theorem \cite{knaster1929beweis}, which asserts that if a non-degenerate $n$-dimensional simplex $\Delta^n \subset \mathbb{R}^n$ is covered by a finite family $\mathcal{F}$ of closed sets such that no point belongs to more than $n$ members of $\mathcal{F}$, then some $F \in \mathcal{F}$ intersects all $n+1$ facets of $\Delta^n$. Karasev \cite[Theorem~5.3]{karasev} obtained a common generalization of the KKM Theorem and the Lebesgue Covering Theorem to the class of simple polytopes. Namely, if an $n$-dimensional simple polytope $P \subset \mathbb{R}^n$ is covered by a finite family $\mathcal{F}$ of closed sets such that no point belongs to more than~$n$ members of $\mathcal{F}$, then some $F \in \mathcal{F}$ intersects at least $n+1$ distinct facets of $P$. Another generalization of the Lebesgue Covering Theorem is due to Barali\'c and \v{Z}ivaljevi\'c \cite[Theorem~3.1]{baralic}, who extended this result to the class of $n$-colorable simple polytopes. More precisely, they showed that if an $n$-colorable simple polytope $P$ of dimension $n$ is covered by a finite family $\mathcal{F}$ of closed sets such that each point of~$P$ belongs to at most $n$ members of $\mathcal{F}$, then a connected component of some set $F \in \mathcal{F}$ intersects at least two distinct facets of $P$ of the same color.

There is also an alternative version of the Lebesgue Covering Theorem \cite[Theorem~4.3]{karasev}, which is equivalent both to the Brouwer Fixed Point Theorem and to the $n$-dimensional Hex Theorem \hbox{\cite[Theorem~4.1]{idzik2021equivalent}}, \cite{gale}. Consequently, it is also equivalent to the Lebesgue Covering Theorem. In view of the apparent lack of a generally accepted name for this version\footnote{In \cite{karasev}, this result is described as another version of the Lebesgue Covering Theorem, whereas in \cite{baralic}, it is called the $n$-dimensional Hex Theorem, a name also used for its discrete counterpart. In \cite{idzik2021equivalent}, it is referred to as the Indexed Closed Cover Theorem.} and its close relationship with the classical result of Lebesgue, we shall refer to it throughout the paper as the Lebesgue Crossing Theorem. To state this result, we denote the $i$th pair of opposite faces of the unit cube $I^n=[0,1]^n$ by
\begin{align*}
I^n_{i ,-} = \left\{z \in I^n \colon\, z_i = 0\right\},\; I^n_{i ,+} = \left\{z \in I^n \colon\, z_i = 1\right\}
\end{align*}
for $1 \le i \le n$.

\begin{tw}[Lebesgue Crossing Theorem]\label{tw:crossing}
Let $n \in \mathbb{N}$ and $\left\{F_i\right\}_{i=1}^n$ be a~family of closed sets that covers~$I^n$. Then, for some $i \in [n]$, there exists a connected component of $F_i$ that intersects both $I^n_{i, -}$ and~$I^n_{i, +}$.
\end{tw}

A closely related result stated by Steinhaus \cite{kalejdoskop} in 1954, known as the Steinhaus Chessboard Theorem, can be formulated as follows.

\textit{Let some segments of the chessboard be mined. Assume that the king cannot go across the chessboard from 
the left edge to the right one without meeting a mined square. Then the rook can go from upper edge to the 
lower one moving exclusively on mined segments.}

The possibility of a natural generalization of the Steinhaus Chessboard Theorem to higher dimensions was observed by Tkacz and Turza\'nski \cite{tkacz}. This observation gave rise to two versions of the $n$-dimensional Steinhaus Chessboard Theorem, which we state below. For this purpose, given $n, k \in \mathbb{N}$, let $\mathcal{K}_k^n$ denote the family of $k^n$ closed cubes obtained by dividing each edge of $I^n$ into $k$ equal parts.

\begin{tw}[$n$-dimensional Steinhaus Chessboard Theorem -- weak version]\label{tw:sctweak}
\leavevmode\\
Let $n, k \in \mathbb{N}$ and \hbox{$F \colon \mathcal{K}_k^n \to [n]$}. Then, there exist an index $i \in [n]$ and a subfamily $\left\{P_j\right\}_{j=1}^r \subset \mathcal{K}_k^n$ for some $r \in \mathbb{N}$ such that $F(P_j) = i$ for every $j \in [r]$, and $P_1 \cap I^n_{i, -} \neq \emptyset \neq P_r \cap I^n_{i, +}$, and \hbox{$P_j \cap P_{j+1} \neq \emptyset$} for every $j \in [r-1]$.
\end{tw}

\begin{tw}[$n$-dimensional Steinhaus Chessboard Theorem -- strong version]\label{tw:sct}
\leavevmode\\
Let $n, k \in \mathbb{N}$ and $F \colon \mathcal{K}_k^n \to [n]$. Then, there exist an index $i \in [n]$ and a subfamily \hbox{$\left\{P_j\right\}_{j=1}^r \subset \mathcal{K}_k^n$} for some $r \in \mathbb{N}$ such that $F(P_j) = i$ for every $j \in [r]$, and $P_1 \cap I^n_{i, -} \neq \emptyset \neq P_r \cap I^n_{i, +}$, and \hbox{$\dim(P_j \cap P_{j+1}) \ge i-1$} for every $j \in [r-1]$.
\end{tw}

For $n=2$, the strong version reduces to the original Steinhaus Chessboard Theorem. An algorithmic proof of the weak version for arbitrary $n$ was given by Tkacz and Turza\'nski \cite[Theorem~1]{tkacz}, while the strong version was subsequently established in all dimensions by Turza\'nski and Ziajor \cite{turzanskigenchess}, also by means of an algorithmic argument. It is worth noting that the $n$-dimensional Steinhaus Chessboard Theorem is closely related to the $n$-dimensional Hex Theorem \cite{gale}.

It is easy to see that the Lebesgue Crossing Theorem is a topological analogue of the weak version of the $n$-dimensional Steinhaus Chessboard Theorem. Indeed, it suffices to apply Theorem~\ref{tw:crossing} to the sets $A_i = \bigcup F^{-1}\bracl{\left\{i\right\}}$ for $i \in [n]$, where $F \colon \mathcal{K}_k^n \to [n]$. Moreover, in view of the equivalence between the weak version of the $n$-dimensional Steinhaus Chessboard Theorem and the Brouwer Fixed Point Theorem \cite[Theorem~2.4]{tkacz2011bolzano}, it follows that these two results are also equivalent to the Lebesgue Crossing Theorem.

In \cite[Theorem~A]{dybowski2026lebesgue}, the author proposed the following topological analogue of the strong version of the $n$-dimensional Steinhaus Chessboard Theorem.

\begin{tw}\label{tw:intro}
Let $n \in \mathbb{N}$ and $\left\{A_i\right\}_{i=1}^n$ be a family of closed sets that covers $I^n$. Then, there exists an~index $i \in [n]$ such that for every closed subset $Z \subset I^n$ satisfying $\dim Z \le i-2$, there exists a~connected component of $A_i \setminus Z$ that intersects both $I^n_{i, -}$ and $I^n_{i, +}$.
\end{tw}

It generalizes the Lebesgue Crossing Theorem, as is seen by taking $Z=\emptyset$. For the deduction of the strong version from this result, see \cite[Section~4]{dybowski2026lebesgue} or the proof of Corollary~\ref{cor:sct}. Independently of Theorem~\ref{tw:intro}, the author provided a purely topological proof of the strong version of the $n$-dimensional Steinhaus Chessboard Theorem and showed that it is equivalent to the Brouwer Fixed Point Theorem \cite[Theorem~4.5]{dybowski2026lebesgue}. 

For further results related to the Steinhaus Chessboard Theorem, the Lebesgue Covering Theorem, and the Lebesgue Crossing Theorem, we refer the reader to \cite{kulpa2000steinhaus, boronskiturzanskichessboard, tkacz2023multilabeled, dybowskigorka, matouvsek, matdinov, karasev2, crabb2024, ivanov2020cubes}.

\medskip

The main purpose of this paper is to establish the following strengthening and extension of both Theorem~\ref{tw:intro} and the Lebesgue Crossing Theorem.

\begin{twmainA}\label{tw:genlebesgueessentialuniform}
Let $X$ be a compact metric space, $n \in\mathbb{N}$, and $\left\{\brac{F_{i, -}, F_{i, +}}\right\}_{i=1}^n$ be an essential\footnote{See Definition \ref{defi:essential}.} family in~$X$. Moreover, let $\left\{A_i\right\}_{i=1}^n$ be a family of closed sets that covers $X$. Then, there exist an index $i \in [n]$ and a connected component $C$ of $A_i$ such that for every subset $Z \subset X$ satisfying $\dim Z \le i-2$ there exists a compact and connected subset $C' \subset C \setminus Z$ that intersects both $F_{i, -}$ and $F_{i, +}$.
\end{twmainA}

In \cite[Question~A]{dybowski2026lebesgue}, the author asked whether the assumption that $Z$ is closed could be omitted in Theorem~\ref{tw:intro} and established that this is indeed the case for $n=2$ \cite[Corollary~4.10]{dybowski2026lebesgue}. Theorem~\ref{tw:genlebesgueessentialuniform} answers this question in the affirmative for arbitrary $n$ and yields a stronger conclusion than the one originally sought. Besides implying the strong version of the $n$-dimensional
Steinhaus Chessboard Theorem, our main result immediately yields a key lemma \cite[Lemma~1.8.16]{engelkingdimension} in the proof of the Mazurkiewicz Theorem
\cite[Theorem~1.8.18]{engelkingdimension}, a classical result in dimension theory. Thus, the Mazurkiewicz Theorem can be deduced from Theorem~\ref{tw:genlebesgueessentialuniform}. For the reader's convenience, we state both the lemma and the theorem below.

\begin{lem}\label{lem:tomazurkiewiczintro}
Let $n \in \mathbb{N}$ and let $Z \subset I^n$ be an arbitrary subset satisfying $\dim Z \le n-2$. Then, for every $i \in [n]$, there exists a compact and connected subset of $I^n \setminus Z$ that intersects both $I^n_{i,-}$ and~$I^n_{i,+}$.
\end{lem}

\begin{tw}[Mazurkiewicz Theorem]\label{tw:mazurkiewicz}
Let $n \in \mathbb{N}$ and let $G \subset \mathbb{R}^n$ be a connected open subset. If $M \subset G$ satisfies $\dim M \le n-2$, then $M$ does not cut $G$, i.e., for every pair of points $x, y \in G \setminus M$, there exists a~compact and connected subset $C \subset G \setminus M$ containing both $x$ and $y$.
\end{tw}

\medskip

The remainder of this paper is organized as follows. In Section~\ref{sec:prelim}, we recall the definitions of a~partition and an essential family, collect some well-known facts and establish several auxiliary results concerning partitions. In Section~\ref{sec:mainres}, we prove Theorem~\ref{tw:genlebesgueessentialuniform} and derive some immediate consequences, including Lemma~\ref{lem:tomazurkiewiczintro}, which plays a key role in the proof of the Mazurkiewicz Theorem. We conclude the paper with a short proof of the strong version of the $n$-dimensional Steinhaus Chessboard Theorem. Although this proof can also be found in \cite[Section~4]{dybowski2026lebesgue}, we include it here for the reader's convenience and for the sake of completeness.

\section{Preliminaries}\label{sec:prelim}
Let $\mathbb{Z}_+ := \mathbb{N} \cup \left\{0\right\}$ and $[n] := \left\{1, \ldots, n\right\}$ for $n \in \mathbb{N}$, with the convention that $[0] := \emptyset$. For $\varepsilon \in \left\{-, +\right\}$, we denote the opposite sign by~$\varepsilon^*$. We also adopt the convention that $\bigcup_{i=n_2}^{n_1} A_i = \emptyset$ whenever $n_1 < n_2$. Recall that the small inductive dimension, the large inductive dimension, and the covering dimension coincide for separable metric spaces \cite[Theorem~1.7.7]{engelkingdimension}. Since our considerations involving dimension are restricted to such spaces, we shall use the covering dimension $\dim$ throughout the paper.

\begin{defi}[{\cite[Definition 1.1.3]{engelkingdimension}}]\label{defi:partition}
Let $X$ be a topological space and $A, B \subset X$ be disjoint subsets. We say that a subset $L \subset X$ is a \texttt{partition between $A$ and $B$} if there exists a pair of open subsets $U, V \subset X$ such that
\setlength{\abovedisplayskip}{3pt}
\setlength{\abovedisplayshortskip}{3pt}
\begin{align*}
A \subset U, \quad B \subset V, \quad U \cap V = \emptyset, \quad X \setminus L = U \cup V.
\end{align*}
\end{defi}

Clearly, every partition is closed. Partitions play a fundamental role in the study of covering dimension and of the small and large inductive dimensions. The following definition uses partitions to describe essentiality, a central notion in dimension theory.

\begin{defi}[{\cite[Section 3.1]{van2001infinite}}]\label{defi:essential}
Let $X$ be a topological space and $\Gamma$ be a set. A family $\left\{(A_i, B_i)\right\}_{i \in \Gamma}$ of pairs of disjoint closed subsets of $X$ is \texttt{essential} if for every family $\left\{L_i\right\}_{i \in \Gamma}$ of closed subsets of $X$ such that $L_i$ is a partition between $A_i$ and $B_i$ for every $i \in \Gamma$, it follows that $\bigcap_{i \in \Gamma} L_i \neq \emptyset$.
\end{defi}

A theorem of Eilenberg and Otto \cite{eilenberg}, \cite[Theorem~1.7.9]{engelkingdimension} characterizes the dimension of separable metric spaces in terms of essential families. Namely, for every separable metric space $X$ and every $n \ge 1$, we have $\dim X \ge n$ if and only if $X$ admits an essential family of $n$ pairs of disjoint closed subsets of $X$. A classical example is the family $\bigl\{(I^n_{i, -}, I^n_{i, +})\bigr\}_{i=1}^n$ of pairs of opposite faces of the unit cube~$I^n$, which is essential in $I^n$ \cite[Theorem~1.8.1]{engelkingdimension}. The characterization thus gives $\dim \mathbb{R}^n \ge \dim I^n \ge n$ \hbox{\cite[Theorem~1.8.3]{engelkingdimension}}. Moreover, the essentiality of the family $\bigl\{(I^n_{i,-}, I^n_{i,+})\bigr\}_{i=1}^n$ plays a key role in the proof of the Lebesgue Covering Theorem \cite[Theorem~1.8.20]{engelkingdimension}. This property is equivalent to the Brouwer Fixed Point Theorem \cite[Problem~1.8.B(a)]{engelkingdimension} and hence also to the Lebesgue Covering Theorem. Likewise, the countably many pairs of opposite faces of the Hilbert cube form an essential family \hbox{\cite[Theorem~1.8.2]{engelkingdimension}}.

For the unit cube $I^n$, one can say more about the intersection of partitions corresponding to all but one pair of opposite faces. If $n \ge 2$ and $L_i$ is a partition between $I^n_{i, -}$ and $I^n_{i, +}$ for each \hbox{$2 \le i \le n$}, then there exists a connected component of the set $\bigcap_{i=2}^n L_i$ that intersects both $I^n_{1, -}$ and~$I^n_{1, +}$ \hbox{\cite[Lemma~1.8.15]{engelkingdimension}}. This result is used in \cite{engelkingdimension} to establish Lemma~\ref{lem:tomazurkiewiczintro} and, subsequently, the
Mazurkiewicz Theorem \cite[Lemma~1.8.16 and Theorem~1.8.18]{engelkingdimension}. As we shall see in Section~\ref{sec:mainres}, Lemma~\ref{lem:tomazurkiewiczintro} also follows directly
from Theorem~\ref{tw:genlebesgueessentialuniform}.

\smallskip
We now recall some well-known facts and derive several auxiliary results concerning partitions for use in Section~\ref{sec:mainres}.

\enlargethispage{1\baselineskip}
\begin{prop}\label{prop:referencefacts}
\begin{enumerate}[label=(\roman*)]
\item[]
\item Let $n \in \mathbb{Z}_+$, $X$ be an arbitrary metric space, and $Z$ be a separable subspace of $X$ such that $\dim Z \le n$. Then, for every pair $A, B \subset X$ of disjoint closed subsets there exists a partition $L$ between $A$ and $B$ such that $\dim\brac{Z \cap L} \le n-1$ \cite[Theorem 1.5.13]{engelkingdimension}. \label{prop:referencefacts::dimZL}
\item Let $X$ be a normal space, $k \in \mathbb{N}$, and $\left\{U_i\right\}_{i=1}^k$ be an open cover of $X$. Then, there exists a~closed cover $\left\{F_i\right\}_{i=1}^k$ of $X$ such that $F_i \subset U_i$ for every $i \in [k]$ \cite[Theorem 1.7.8]{engelkingdimension}. \label{prop:referencefacts::shrinking}
\item Let $C$ be a connected component of a compact metric space $X$. Then, for every open neighborhood $U$ of $C$, there exists a clopen subset $E \subset X$ such that $C \subset E \subset U$ \cite[Lemma~A.10.1]{van2001infinite}.\label{prop:referencefacts::vanclopen}
\item Let $X$ be a compact Hausdorff space and $F_-, F_+ \subset X$ be a pair of disjoint closed subsets such that no connected component of $X$ intersects both $F_-$ and $F_+$. Then, there exists a pair of disjoint clopen subsets $B_-, B_+ \subset X$ such that $F_- \subset B_-$, $F_+ \subset B_+$, and $B_- \cup B_+ = X$ \hbox{\cite[Theorem 47§~II~3]{kuratowski}}. \label{prop:referencefacts::whyburn}
\end{enumerate}
\end{prop}

\begin{lem}\label{lem:partitionavoiding}
Let $X$ be a normal $T_1$-space, $F_-, F_+ \subset X$ be a pair of disjoint closed subsets, and $A \subset X$ be a compact subset with no connected component intersecting both $F_-$ and $F_+$. Then, there exists a~partition $L$ between $F_-$ and $F_+$ such that $L \cap A = \emptyset$.
\end{lem}

\begin{proof}
From Proposition~\ref{prop:referencefacts}~\ref{prop:referencefacts::whyburn} applied to the compact Hausdorff subspace $A$, there exists a pair of disjoint clopen in $A$ subsets $B_-, B_+ \subset A$ such that
\begin{align*}
A \cap F_- \subset B_-,\quad A \cap F_+ \subset B_+, \quad B_- \cup B_+ = A.
\end{align*}
Let $G_- = F_- \cup B_-$ and $G_+ = F_+ \cup B_+$. Since the set $A$ is closed, then $B_-$ and $B_+$ are closed in $X$, so the sets $G_-$ and $G_+$ are closed and disjoint. From normality of $X$, let $U_-, U_+ \subset X$ be a pair of disjoint open subsets such that $G_- \subset U_-$ and $G_+ \subset U_+$. It suffices to put \hbox{$L = X \setminus \brac{U_- \cup U_+}$}.
\end{proof}

\begin{lem}\label{lem:intersectionofnewpartitions}
Let $k \in \mathbb{N}$, $X$ be an arbitrary metric space, $Z \subset X$ be a~separable subspace of $X$ such that $\dim Z \le k-1$, and $\left\{\brac{F_{i, -}, F_{i, +}}\right\}_{i=1}^k$ be a family of pairs of disjoint closed subsets of $X$. Then, there exists a family $\left\{L_i\right\}_{i=1}^k$ of subsets of $X$ such that for every $i \in [k]$ the set $L_i$ is a~partition between $F_{i, -}$ and $F_{i, +}$, and
\begin{align*}
\textstyle Z \cap \bigcap_{i=1}^k L_i = \emptyset.
\end{align*}
\end{lem}

\begin{proof}
Let $Z_0 = Z$. Since $\dim Z_0 \le k-1$, then Proposition~\ref{prop:referencefacts}~\ref{prop:referencefacts::dimZL} yields a partition $L_{1}$ between $F_{1, -}$ and $F_{1, +}$ such that $\dim Z_{1} \le k-2$ where $Z_{1} = L_{1} \cap Z_0$. Proceeding by induction, we construct, using Proposition~\ref{prop:referencefacts}~\ref{prop:referencefacts::dimZL}, families of sets $\left\{L_i\right\}_{i=1}^k$ and $\left\{Z_i\right\}_{i=1}^{k}$ such that for every $i \in [k]$ it follows that $\dim Z_i \le k-i-1$, the set $L_i$ is a partition between $F_{i, -}$ and $F_{i, +}$, and $Z_i = L_i \cap Z_{i-1}$. In particular, $\dim Z_k \le -1$, so $Z_k = \emptyset$. Thus, since $Z_i = L_i \cap Z_{i-1}$ for $i \in [k]$, then $Z \cap \bigcap_{i=1}^k L_i = \emptyset$.
\end{proof}

\begin{lem}\label{lem:newpartition}
Let $X$ be an arbitrary topological space, $F_-, F_+ \subset X$ be a pair of disjoint closed subsets, $L \subset X$ be a partition between $F_-$ and $F_+$, and $U \subset X$ be an open neighborhood of $L$. Then, there exists a pair of disjoint closed subsets $G_-, G_+ \subset X$ such that
\begin{align*}
F_- \subset G_-,\;\; F_+ \subset G_+,\;\; X \setminus U \subset G_- \cup G_+.
\end{align*}
\end{lem}

\begin{proof}
Let $V_-, V_+ \subset X$ be a pair of disjoint open subsets such that 
\begin{align*}
F_- \subset V_-,\;\; F_+ \subset V_+, \;\; X \setminus L = V_- \cup V_+.
\end{align*}
Let
\begin{align*}
G_- = F_- \cup \brac{X \setminus \brac{U \cup V_+}},\;\; G_+ = F_+ \cup \brac{X \setminus \brac{U \cup V_-}}.
\end{align*}
The sets $G_-$ and $G_+$ are closed and disjoint. Clearly, $F_- \subset G_-$ and $F_+ \subset G_+$. Moreover, since $V_- \cap V_+ = \emptyset$, then
\begin{align*}
X \setminus U &= \brac{X \setminus \brac{U \cup V_+}} \cup \brac{X \setminus \brac{U \cup V_-}} \subset G_- \cup G_+ \qedhere.
\end{align*}
\end{proof}

\section{Main result}\label{sec:mainres}

\begin{twmainA}\label{tw:genlebesgueessentialuniform}
Let $X$ be a compact metric space, $n \in\mathbb{N}$, and $\left\{\brac{F_{i, -}, F_{i, +}}\right\}_{i=1}^n$ be an essential family in~$X$. Moreover, let $\left\{A_i\right\}_{i=1}^n$ be a family of closed sets that covers $X$. Then, there exist an index $i \in [n]$ and a connected component $C$ of $A_i$ such that for every subset $Z \subset X$ satisfying $\dim Z \le i-2$ there exists a compact and connected subset $C' \subset C \setminus Z$ that intersects both $F_{i, -}$ and $F_{i, +}$.
\end{twmainA}

Let us observe that the assumptions of this result imply that $\dim X \ge n$. To prove Theorem~\ref{tw:genlebesgueessentialuniform}, we first establish the following auxiliary lemma.
\enlargethispage{1\baselineskip}

\begin{lem}\label{lem:componentstouniformlebesgue}
Let $X$ be a metric space, $A \subset X$ be a compact subset, $k \in \mathbb{N}$, and $\left\{(F_{j, -}, F_{j, +})\right\}_{j=1}^k$ be a family of pairs of disjoint closed subsets of $X$. Let us assume that for every connected component $C$ of $A$ there exists a family $\left\{L_j\right\}_{j=1}^k$ of closed subsets of $X$ such that for every $j \in [k]$ the set $L_j$ is a~partition between $F_{j, -}$ and $F_{j, +}$, and
\begin{align*}
\textstyle C \cap \bigcap_{j=1}^k L_j = \emptyset.
\end{align*}
Then, there exists a family $\bigl\{L_j'\bigr\}_{j=1}^k$ of closed subsets of $X$ such that for every $j \in [k]$ the set $L_j'$ is a~partition between $F_{j, -}$ and $F_{j, +}$, and
\begin{align*}
\textstyle A \cap \bigcap_{j=1}^k L_j' = \emptyset.
\end{align*}
\end{lem}

\begin{proof}
We can assume that $A \neq \emptyset$. Let $\mathcal{C}$ be the family of all connected components of the set $A$ and let us fix $C \in \mathcal{C}$. Then, there exist a~family $\big\{\bigl(U_{C, j, -}, U_{C, j, +}\bigr)\big\}_{j=1}^k$ of pairs of disjoint open subsets of~$X$ and a~family $\left\{L_{C, j}\right\}_{j=1}^k$ of closed subsets of $X$ such that for every $j \in [k]$ the set $L_{C, j}$ is a~partition between $F_{j, -}$ and $F_{j, +}$, and 
\begin{align*}
\textstyle F_{j, \varepsilon} \subset U_{C, j, \varepsilon},\; \quad X \setminus L_{C, j} =  U_{C, j, -} \cup U_{C, j, +},\; \quad C \cap \bigcap_{i=1}^k L_{C, i} = \emptyset
\end{align*}
for every $j \in [k]$ and $\varepsilon \in \left\{-, +\right\}$. Let
\begin{align*}
\textstyle W_C = A \cap \bigcup_{j=1}^k \bigl(U_{C, j, -} \cup U_{C, j, +}\bigr) = A \setminus \bigcap_{j=1}^k L_{C, j} \supset C.
\end{align*}
The set $W_C$ is an open neighborhood of $C$ in $A$. Therefore, by virtue of Proposition~\ref{prop:referencefacts}~\ref{prop:referencefacts::vanclopen}, there exists a~clopen in $A$ subset $E_C \subset A$ such that $C \subset E_C \subset W_C$. Consequently, the family $\left\{E_C\right\}_{C \in \mathcal{C}}$ constitutes an open cover of $A$ with respect to the subspace topology on $A$. Since the set $A$ is compact, there exists a finite subcover $\left\{E_{C_r}\right\}_{r=1}^m$ for some $m \in \mathbb{N}$ and $C_r \in \mathcal{C}$ for $r \in [m]$. We put
\begin{align*}
\textstyle H_r = E_{C_r} \setminus \bigcup_{i=1}^{r-1} E_{C_i}
\end{align*}
for $r \in [m]$. Since the sets $E_{C_i}$ are clopen in $A$, then the sets $H_r$ are also clopen in $A$. Thus the sets $H_r$ are compact in $X$. Moreover, the sets $H_r$ are pairwise disjoint, $\left\{H_r\right\}_{r=1}^m$ is a cover of $A$, and $H_r \subset E_{C_r} \subset W_{C_r}$ for $r \in [m]$.

Let us fix $r \in [m]$. Since 
\begin{align*}
\textstyle H_r \subset W_{C_r} \subset \bigcup_{j=1}^k \brac{U_{C_r, j, -} \cup U_{C_r, j, +}},
\end{align*}
then the family $\mathcal{U}_r = \left\{H_r \cap U_{C_r, j, \varepsilon}\colon\; j \in [k], \varepsilon \in \left\{-, +\right\}\right\}$ is a finite open in $H_r$ cover of the set~$H_r$. By virtue of Proposition~\ref{prop:referencefacts}~\ref{prop:referencefacts::shrinking}, there exists a closed in $H_r$ cover $\mathcal{G}_r = \left\{G_{C_r, j, \varepsilon}\colon\; j \in [k], \varepsilon \in \left\{-, +\right\}\right\}$ of the set~$H_r$ such that $G_{C_r, j, \varepsilon} \subset H_r \cap U_{C_r, j, \varepsilon}$ for every $j \in [k]$ and $\varepsilon \in \left\{-, +\right\}$. Since $H_r$ is closed in $X$, so are the sets $G_{C_r,j,\varepsilon}$. For $j \in [k]$, we put
\begin{align*}
\textstyle F'_{j, -} = F_{j, -} \cup \bigcup_{r=1}^m G_{C_r, j, -}, \quad F'_{j, +} = F_{j, +} \cup \bigcup_{r=1}^m G_{C_r, j, +}.
\end{align*}

Let us fix $j \in [k]$. Clearly, the sets $F_{j, -}'$ and $F_{j, +}'$ are closed. Moreover, since
\begin{itemize}
\item $F_{j, -} \cap F_{j, +} = \emptyset$;
\item $G_{C_r, j, -} \cap G_{C_r, j, +} \subset U_{C_r, j, -} \cap U_{C_r, j, +} = \emptyset$ for $r \in [m]$;
\item $G_{C_{r_1}, j, -} \cap G_{C_{r_2}, j, +} \subset H_{r_1} \cap H_{r_2} = \emptyset$ for distinct $r_1, r_2 \in [m]$;
\item $F_{j, \varepsilon} \cap G_{C_r, j, \varepsilon^*} \subset F_{j, \varepsilon} \cap U_{C_r, j, \varepsilon^*} \subset U_{C_r, j, \varepsilon} \cap U_{C_r, j, \varepsilon^*} = \emptyset$ for $r \in [m]$ and $\varepsilon \in \left\{-, +\right\}$,
\end{itemize}
then $F'_{j, -} \cap F'_{j, +} = \emptyset$. For $j \in [k]$, let $U'_{j, -}, U'_{j, +} \subset X$ be a pair of disjoint open subsets such that $F'_{j, -} \subset U'_{j, -}$ and $F'_{j, +} \subset U'_{j, +}$. Finally, we put 
\begin{align*}
L'_j = X \setminus \brac{U'_{j, -} \cup U'_{j, +}}
\end{align*} 
for $j \in [k]$. Clearly, the sets $L'_j$ are partitions between sets $F'_{j, -}$ and $F'_{j, +}$. Consequently, the sets $L'_j$ are partitions between sets $F_{j, -}$ and $F_{j, +}$. Therefore
\begin{align*}
A &=\textstyle \bigcup_{r=1}^m H_r = \bigcup_{r=1}^m \bigcup_{j=1}^k \brac{G_{C_r, j, -} \cup G_{C_r, j, +}} = \bigcup_{j=1}^k \bigcup_{r=1}^m \brac{G_{C_r, j, -} \cup G_{C_r, j, +}}\\& \textstyle\subset \bigcup_{j=1}^k \brac{F_{j, -}' \cup F_{j, +}'} \subset \bigcup_{j=1}^k \brac{U_{j, -}' \cup U_{j, +}'} = X \setminus \bigcap_{j=1}^k L'_j.
\end{align*}
This completes the proof.
\end{proof}

\begin{proof}[Proof of Theorem \ref{tw:genlebesgueessentialuniform}]
Let us suppose to the contrary that the statement does not hold. Then, for each $i \in [n]$ and each connected component $C$ of $A_i$ there exists a subset $Z_{C, i} \subset X$ satisfying $\dim Z_{C, i} \le i-2$ such that
there is no compact and connected subset of $C \setminus Z_{C, i}$ that intersects both $F_{i, -}$ and $F_{i, +}$.
We shall construct inductively a family $\left\{\mathcal{L}_i\right\}_{i=1}^n$ such that for every $i \in [n]$ it follows that
\begin{enumerate}[label=(\alph*)]
 \item $\mathcal{L}_i = \left\{L_{i, j}\right\}_{j=1}^i$; \label{tw:genlebesgue::1}
 \item the set $L_{i, j}$ is a partition between $F_{j, -}$ and $F_{j, +}$ for every $j \in [i]$; \label{tw:genlebesgue::2}
 \item $\brac{\bigcup_{j=1}^i A_j} \cap \brac{\bigcap_{j=1}^i L_{i, j}} = \emptyset$. \label{tw:genlebesgue::3}
 \end{enumerate} 
 For $i=1$ and every connected component $C$ of $A_1$, we have $\dim Z_{C, 1} \le -1$, so $Z_{C, 1} = \emptyset$. Thus, there is no connected component of $A_1$ that intersects both $F_{1, -}$ and $F_{1, +}$. From Lemma~\ref{lem:partitionavoiding}, there exists a~partition $L_{1, 1}$ between $F_{1, -}$ and $F_{1, +}$ such that $L_{1, 1} \cap A_1 = \emptyset$. It suffices to put $\mathcal{L}_1 = \left\{L_{1, 1}\right\}$.
 
 Now, let us fix $1 \le i < n$ and assume that the family $\mathcal{L}_i$ satisfying conditions \ref{tw:genlebesgue::1}, \ref{tw:genlebesgue::2} and \ref{tw:genlebesgue::3} has been constructed. We shall construct $\mathcal{L}_{i+1}$. Let $B_i =  \bigcup_{j=1}^i A_j$. Since $B_i \cap \bigcap_{j=1}^i L_{i, j} = \emptyset$, then there exists a family $\left\{U_j\right\}_{j=1}^i$ of open subsets of $X$ such that $L_{i, j} \subset U_j$ for $j \in [i]$ and $B_i \cap \bigcap_{j=1}^i U_j = \emptyset$. Therefore, by virtue of Lemma \ref{lem:newpartition}, there exists a family $\left\{(G_{j, -}, G_{j, +})\right\}_{j=1}^i$ of pairs of disjoint closed subsets of $X$ such that 
\begin{align*}
F_{j, -} \subset G_{j, -},\quad F_{j, +} \subset G_{j, +}, \quad X \setminus U_j \subset G_{j, -} \cup G_{j, +}
\end{align*}
for $j \in [i]$. Moreover, we put $G_{i+1, -} = F_{i+1, -}$ and $G_{i+1, +} = F_{i+1, +}$. 

Let us fix a connected component $C$ of the set $A_{i+1}$. Since $\dim Z_{C, i+1} \le i-1$, then, by virtue of Lemma \ref{lem:intersectionofnewpartitions}, there exists a family $\left\{P_j\right\}_{j=1}^i$ of closed subsets of $X$ such that the set $P_j$ is a partition between $G_{j, -}$ and $G_{j, +}$ for every $j \in [i]$, and $Z_{C, i+1} \cap \bigcap_{j=1}^i P_j = \emptyset$. Let
\begin{align*}
\textstyle S_C = C \cap \bigcap_{j=1}^i P_j.
\end{align*}
The set $S_C$ is compact and $S_C \subset C \setminus Z_{C, i+1}$, so there is no compact and connected subset of $S_C$ that intersects both $G_{i+1, -}$ and $G_{i+1, +}$. By virtue of Lemma \ref{lem:partitionavoiding}, there exists a partition $P_{i+1}$ between $G_{i+1, -}$ and $G_{i+1, +}$ such that $S_C \cap P_{i+1} = \emptyset$. Thus
\begin{align*}
\textstyle C \cap \bigcap_{j=1}^{i+1} P_{j} = \emptyset.
\end{align*}
Since $C$ was an arbitrary connected component of $A_{i+1}$, Lemma \ref{lem:componentstouniformlebesgue} yields a family $\left\{L_{i+1, j}\right\}_{j=1}^{i+1}$ of closed subsets of $X$ such that for every $j \in [i+1]$ the set $L_{i+1, j}$ is a~partition between $G_{j, -}$ and $G_{j, +}$, and
\begin{align}\label{tw:genlebesgueessentialuniform::p1}
\textstyle A_{i+1} \cap \bigcap_{j=1}^{i+1} L_{i+1, j} = \emptyset.
\end{align}
Clearly, the sets $L_{i+1, j}$ are also partitions between $F_{j, -}$ and $F_{j, +}$ for $j \in [i + 1]$. Moreover, since
\begin{align*}
L_{i+1, j} \subset X \setminus \brac{G_{j, -} \cup G_{j, +}} \subset U_j
\end{align*}
for $j \in [i]$, then
\begin{align*}
\textstyle \brac{\bigcup_{j=1}^i A_j} \cap \brac{\bigcap_{j=1}^i L_{i+1, j}} = B_i \cap \bigcap_{j=1}^i L_{i+1, j} \subset B_i \cap \bigcap_{j=1}^i U_j = \emptyset.
\end{align*}
Combining this with \eqref{tw:genlebesgueessentialuniform::p1}, we obtain
\begin{align*}
\textstyle \brac{\bigcup_{j=1}^{i+1} A_j} \cap \brac{\bigcap_{j=1}^{i+1} L_{i+1, j}} = \emptyset,
\end{align*}
so it suffices to put $\mathcal{L}_{i+1} = \left\{L_{i+1, j}\right\}_{j=1}^{i+1}$. This completes the inductive construction.

Let us now consider the family $\mathcal{L}_n = \left\{L_{n, j}\right\}_{j=1}^n$. From \ref{tw:genlebesgue::3}, we get
\begin{align*}
\textstyle \brac{\bigcup_{j=1}^n A_j} \cap \brac{\bigcap_{j=1}^n L_{n, j}} = \emptyset.
\end{align*}
Since the family $\left\{A_j\right\}_{j=1}^n$ covers $X$, then $\bigcap_{j=1}^n L_{n, j} = \emptyset$. On the other hand, from \ref{tw:genlebesgue::2}, the set $L_{n, j}$ is a~partition between $F_{j, -}$ and $F_{j, +}$ for every $j \in [n]$, which directly contradicts the fact that the family $\left\{\brac{F_{i, -}, F_{i, +}}\right\}_{i=1}^n$ is essential.
\end{proof}

Since the family $\bigl\{(I^n_{i, -}, I^n_{i, +})\bigr\}_{i=1}^n$ is essential in $I^n$ \cite[Theorem~1.8.1]{engelkingdimension}, then we obtain the following corollaries.

\begin{cor}\label{cor:mainresult}
Let $n \in\mathbb{N}$, and $\left\{A_i\right\}_{i=1}^n$ be a family of closed sets that covers $I^n$. Then, there exist an index $i \in [n]$ and a connected component $C$ of $A_i$ such that for every subset $Z \subset I^n$ satisfying $\dim Z \le i-2$ there exists a compact and connected subset $C' \subset C \setminus Z$ that intersects both $I^n_{i, -}$ and~$I^n_{i, +}$.
\end{cor}

Taking $A_n = I^n$ and $A_i = \emptyset$ for every $i \in [n-1]$ in Corollary~\ref{cor:mainresult} and permuting the coordinates if necessary, we recover Lemma~\ref{lem:tomazurkiewiczintro}, which we restate below.

\begin{cor}\label{cor:tomazurkiewicz}
Let $n \in \mathbb{N}$ and let $Z \subset I^n$ be an arbitrary subset satisfying $\dim Z \le n-2$. Then, for every $i \in [n]$, there exists a compact and connected subset of $I^n \setminus Z$ that intersects both $I^n_{i,-}$ and~$I^n_{i,+}$.
\end{cor}

Corollary~\ref{cor:tomazurkiewicz} appears as Lemma~1.8.16
in \cite{engelkingdimension} and plays a key role
in the proof of the Mazurkiewicz Theorem (Theorem~\ref{tw:mazurkiewicz}). Following the geometric argument in the proof of \cite[Theorem~1.8.18]{engelkingdimension}, we thus obtain the Mazurkiewicz Theorem as a consequence of Theorem~\ref{tw:genlebesgueessentialuniform}.

\begin{cor}\label{cor:mainresult2}
Let $n \in \mathbb{N}$ and $\left\{A_i\right\}_{i=1}^n$ be a family of closed sets that covers $I^n$. Then, there exists an index $i \in [n]$ such that for every subset $Z \subset I^n$ satisfying $\dim Z \le i-2$ there exists a connected component of the set $A_i \setminus Z$ that intersects both $I^n_{i, -}$ and $I^n_{i, +}$.
\end{cor}

This gives an affirmative answer to Question A in \cite{dybowski2026lebesgue}, which asks whether the assumption that the sets $Z$ are closed can be omitted from Theorem~\ref{tw:intro}. We conclude by using Corollary~\ref{cor:mainresult2} to give a short proof of the strong version of the $n$-dimensional Steinhaus Chessboard Theorem. The proof appears in \cite[Section 4]{dybowski2026lebesgue} and is included here for the reader’s convenience.

To this end, given $n, k \in \mathbb{N}$ and $0 \le i \le n$, let $\text{Skel}_i^{n, k}$ denote the union of the $i$-skeletons of all cubes $K \in \mathcal{K}_k^n$. For technical convenience, we set $\text{Skel}_{-1}^{n, k} = \emptyset$.

\begin{cor}[$n$-dimensional Steinhaus Chessboard Theorem -- strong version]\label{cor:sct}
\leavevmode\\
Let $n, k \in \mathbb{N}$ and $F \colon \mathcal{K}_k^n \to [n]$. Then, there exist an index $i \in [n]$ and a subfamily \hbox{$\left\{P_j\right\}_{j=1}^r \subset \mathcal{K}_k^n$} for some $r \in \mathbb{N}$ such that $F(P_j) = i$ for every $j \in [r]$, and $P_1 \cap I^n_{i, -} \neq \emptyset \neq P_r \cap I^n_{i, +}$, and \hbox{$\dim(P_j \cap P_{j+1}) \ge i-1$} for every $j \in [r-1]$.
\end{cor}

\begin{proof}
Let $A_i = \bigcup F^{-1}\bracl{\left\{i\right\}} \subset I^n$ for $i \in [n]$. Then the family $\left\{A_i\right\}_{i=1}^n$ is a closed cover of $I^n$. Hence, by virtue of Corollary~\ref{cor:mainresult2}, let $i \in [n]$ be an index such that for every subset $Z \subset I^n$ satisfying $\dim Z \le i-2$ there exists a connected component of the set $A_i \setminus Z$ that intersects both $I^n_{i, -}$ and $I^n_{i, +}$. In particular, since $\dim \text{Skel}_{i-2}^{n, k} = i-2$, there exists a connected component $S$ of $A_i \setminus \text{Skel}_{i-2}^{n, k}$ that intersects both $I^n_{i,-}$ and $I^n_{i,+}$. By the connectedness of $S \subset A_i$, there exists a family $\left\{P_j\right\}_{j=1}^r \subset \mathcal{K}_k^n$ for some $r \in \mathbb{N}$ such that $F(P_j) = i$ for every $j \in [r]$, and $P_1 \cap I^n_{i, -} \neq \emptyset \neq P_r \cap I^n_{i, +}$, and $P_j \cap P_{j+1} \cap S \neq \emptyset$ for every $j \in [r-1]$. Since $S \cap \text{Skel}_{i-2}^{n, k} = \emptyset$, then $P_j \cap P_{j+1} \not\subset \text{Skel}_{i-2}^{n, k}$ for any $j \in [r-1]$. Consequently, $\dim(P_j \cap P_{j+1}) \ge i-1$ for every $j \in [r-1]$, which completes the proof.
\end{proof}

\medskip
\textbf{Disclosure of AI Assistance:} The proofs were developed through discussions between the author and ChatGPT-6 Astra, which was also used to improve the language of the manuscript. All mathematical arguments and proofs in the final manuscript were written and verified by the author.


\bibliography{topo_analogue_lebesgue}{}

@misc{dybowski2026lebesgue,
  title={Lebesgue Covering Theorem and level sets of continuous functions},
  author={Dybowski, M.},
  year={2026},
  howpublished = "arXiv preprint: \url{https://arxiv.org/abs/2602.13883v3}"
}

@book{engelkingdimension,
  title={Theory of {D}imensions, {F}inite and {I}nfinite},
  author={Engelking, R.},
  journal={Sigma Ser. Pure Math.},
  volume={10},
  year={1995},
  publisher={Heldermann Verlag}
}

@book{van2001infinite,
  title={The {I}nfinite-{D}imensional {T}opology of {F}unction {S}paces},
  author={{V}an Mill, J.},
  volume={64},
  year={2001},
  publisher={North-Holland Mathematical Library, North-Holland}
}

@book{kuratowski,
  title={Topology: Volume II},
  author={Kuratowski, K.},
  year={1968},
  publisher={Academic Press and PWN}
}

@article{eilenberg,
  title={Quelques propri{\'e}t{\'e}s caract{\'e}ristiques de la dimension},
  author={Eilenberg, S. and Otto, E.},
  journal={Fund. Math.},
  volume={31},
  pages={149--153},
  year={1938},
  publisher={Instytut Matematyczny Polskiej Akademii Nauk}
}

@article{tkacz2011bolzano,
  title={The {B}olzano-{P}oincar{\'e} type theorems},
  author={Tkacz, P. and Turza{\'n}ski, M.},
  journal={Int. J. Math. Math. Sci.},
  volume={2011},
  number={1},
  pages={793848},
  year={2011},
  publisher={Wiley Online Library}
}

@article{gale,
  title={The game of {H}ex and the {B}rouwer fixed-point theorem},
  author={Gale, D.},
  journal={Am. Math. Mon.},
  volume={86},
  number={10},
  pages={818--827},
  year={1979},
  publisher={Taylor \& Francis}
}

@book{kalejdoskop,
  title={Kalejdoskop {M}atematyczny},
  author={Steinhaus, H.},
  year={1954},
  publisher={PWN}
}

@article{tkacz,
  title={An n-dimensional version of {S}teinhaus' chessboard theorem},
  author={Tkacz, P. and Turza{\'n}ski, M.},
  journal={Topol. Its Appl.},
  volume={155},
  number={4},
  pages={354--361},
  year={2008},
  publisher={Elsevier}
}

@article{karasev,
  title={Covering dimension using toric varieties},
  author={Karasev, R. N.},
  journal={Topol. Its Appl.},
  volume={177},
  pages={59--65},
  year={2014},
  publisher={Elsevier}
}

@misc{turzanskigenchess,
  title={The game of {H}ex, n-dimensional chessboard and fixed point theorem},
  author={Turza{\'n}ski, M. and Ziajor, G.},
  year={2022},
  howpublished = "preprint: \url{https://doi.org/10.21203/rs.3.rs-2374989/v1}"
}

@article{idzik2021equivalent,
  title={Equivalent forms of the {B}rouwer fixed point theorem {II}},
  author={Idzik, A. and Kulpa, W. and Ma{\'c}kowiak, P.},
  year={2021},
  volume={57},
  journal={Topol. Methods Nonlinear Anal.},
  pages={57–71}
}

@article{knaster1929beweis,
  title={Ein {B}eweis des {F}ixpunktsatzes f{\"u}r n-dimensionale {S}implexe},
  author={Knaster, B. and Kuratowski, K. and Mazurkiewicz, S.},
  journal={Fund. Math.},
  volume={14},
  number={1},
  pages={132--137},
  year={1929},
  publisher={Polska Akademia Nauk. Instytut Matematyczny PAN}
}

@article{baralic,
  title={Colorful versions of the {L}ebesgue, {KKM}, and {H}ex theorem},
  author={Barali{\'c}, {\DJ}. and {\v{Z}}ivaljevi{\'c}, R.},
  journal={Comb. Theory Ser. A},
  volume={146},
  pages={295--311},
  year={2017},
  publisher={Elsevier}
}

@incollection{boronskiturzanskichessboard,
  title={Chessboard theorems as a universal tool in fixed point theory},
  booktitle={A quarter-century of {F}aculty of {M}athematics and {N}atural {S}ciences. {S}chool of {E}xact {S}ciences},
  author={Boro{\'n}ski, J. P. and Turza{\'n}ski, M.},
  year={2025},
  pages={205--219},
  publisher={Cardinal Stefan Wyszy{\'n}ski University in Warsaw}
}

@article{dybowskigorka,
  title={Chessboard and level sets of continuous functions},
  author={Dybowski, M. and G{\'o}rka, P.},
  journal={Discrete Comput. Geom.},
  volume={76},
  pages={1763-1785},
  year={2026}
}

@article{matdinov,
  title={Size of components of a cube coloring},
  author={Matdinov, M.},
  journal={Discrete Comput. Geom.},
  volume={50},
  number={1},
  pages={185--193},
  year={2013},
  publisher={Springer}
}

@article{matouvsek,
  title={Large monochromatic components in two-colored grids},
  author={Matou{\v{s}}ek, J. and P{\v{r}}{\'{\i}}v{\v{e}}tiv{\'{y}}, A.},
  journal={SIAM J. Discrete Math.},
  volume={22},
  number={1},
  pages={295--311},
  year={2008},
  publisher={SIAM}
}

@article{tkacz2023multilabeled,
  title={Multilabeled and topological versions of the {H}ex theorem},
  author={Tkacz, P. and Piekarska, M.},
  journal={Topol. Its Appl.},
  volume={332},
  pages={108525},
  year={2023},
  publisher={Elsevier}
}

@misc{crabb2024,
      title={On covering dimension and sections of vector bundles}, 
      author={M. C. Crabb},
      year={2024},
      howpublished = "arXiv preprint: \url{https://arxiv.org/abs/2302.14492v2}"
}

@article{kulpa2000steinhaus,
  title={Steinhaus chessboard theorem},
  author={Kulpa, W. and Socha, L. and Turza{\'n}ski, M.},
  journal={Acta Univ. Carolin. Math. Phys.},
  volume={41},
  number={2},
  pages={47--50},
  year={2000},
  publisher={Charles University in Prague}
}

@article{karasev2,
  title={An analogue of {G}romov’s waist theorem for coloring the cube},
  author={Karasev, R. N.},
  journal={Discrete Comput. Geom.},
  volume={49},
  number={3},
  pages={444--453},
  year={2013},
  publisher={Springer}
}

@misc{ivanov2020cubes,
      title={Cubes and cubical chains and cochains in combinatorial topology}, 
      author={Ivanov, N. V.},
      year={2020},
      howpublished = "arXiv preprint: \url{https://arxiv.org/abs/2012.13104v1}"
}

@article{lebesgue1911non,
  title={Sur la non-applicabilit{\'e} de deux domaines appartenant respectivement {\`a} des espaces {\`a} n et n+p dimensions: {E}xtrait d'une lettre {\`a} {M}.{O}. {B}lumenthal},
  author={Lebesgue, H.},
  journal={Math. Ann.},
  volume={70},
  number={2},
  pages={166--168},
  year={1911},
  publisher={Springer}
}

@article{lebesgue1921correspondances,
  title={Sur les correspondances entre les points de deux espaces},
  author={Lebesgue, H.},
  journal={Fund. Math.},
  volume={2},
  number={1},
  pages={256--285},
  year={1921},
  publisher={Polska Akademia Nauk. Instytut Matematyczny PAN}
}
\bibliographystyle{plain}
\smallskip
	{\small Micha{\l} Dybowski}\\
	\small{Faculty of Mathematics and Information Science,}\\
	\small{Warsaw University of Technology,}\\
	\small{Pl. Politechniki 1, 00-661 Warsaw, Poland} \\
	{\tt michal.dybowski@pw.edu.pl}\\

\end{document}